\documentclass[11pt,a4paper,reqno]{amsart}
\usepackage[T1]{fontenc}
\usepackage{lmodern}
\usepackage{amsmath,amssymb,booktabs}
\usepackage[hmargin=26mm,vmargin=26mm,headheight=14pt,headsep=13pt]{geometry}
\usepackage[expansion=false]{microtype}
\usepackage{needspace}
\usepackage{graphicx}
\usepackage{placeins}
\usepackage[hidelinks,bookmarksnumbered=true]{hyperref}

\hypersetup{
  pdftitle={Reducibility Multiplicities of Cubic Polynomials with Arithmetic-Progression Coefficients and Symmetric Gaps},
  pdfauthor={Tony Newton and Hiroaki Kakuma},
  pdfsubject={},
  pdfkeywords={arithmetic progression, reducible cubic, unitary divisor, elliptic curve, symmetric gaps}
}
\newtheorem{theorem}{Theorem}
\newtheorem{proposition}[theorem]{Proposition}
\newtheorem{corollary}[theorem]{Corollary}
\theoremstyle{definition}

\theoremstyle{remark}
\newtheorem*{remark}{Remark}
\newcommand{\N}{\mathbb N}
\newcommand{\Z}{\mathbb Z}
\newcommand{\Q}{\mathbb Q}

\newcommand{\DOI}[1]{\href{https://doi.org/#1}{\nolinkurl{doi:#1}}}
\DeclareMathOperator{\lcm}{lcm}
\title[Reducibility multiplicities of cubic polynomials]
  {Reducibility Multiplicities of Cubic Polynomials with
   Arithmetic-Progression Coefficients and Symmetric Gaps}

\author[T. Newton]{Tony Newton}
\address{Newton Astro Labs, United Kingdom}
\email{tony.newton79@gmail.com}

\author[H. Kakuma]{Hiroaki Kakuma}
\address{Department of Mathematics, Kaichi Nihonbashi Junior and Senior High School,
Tokyo, Japan}
\email{kakumah@kng.ed.jp}

\date{}

\begin{document}
\begin{abstract}
For each positive integer $d$, let $M(d)$ count the positive integers $a$
coprime to $d$ for which the cubic with coefficients $a,a+d,a+2d,a+3d$
in descending order is reducible over $\Q$. We express $M(d)$ as a count
of unitary divisors and obtain an asymptotic formula for its summatory
function. We prove by exhaustive enumeration that $235855985$ is the
least $d$ with $M(d)\geq4$, and we give an example with $M(d)=5$. An elliptic curve yields infinitely many odd $d$
with $M(d)\geq3$. For any fixed ratios among four or more distinct
admissible divisors, Faltings' theorem gives only finitely many possible
values of $d$.

For coefficient gaps $Bd,(B-1)d,Bd$ with integral $B\geq2$, the analogous
count $M_B(d)$ is unbounded as $B$ varies for each fixed $d$. For each
fixed $B$, unboundedness of $M_B$ as $d$ varies is equivalent to unboundedness of $M$.
We prove that $M_{163}(1)=6$ and that $163$ is the least $B$ with
$M_B(1)\geq6$. Whether $M(d)\geq6$ for some $d$ remains open.
\end{abstract}
\maketitle

\section{Introduction}\label{sec:introduction}

For a fixed common difference, how many arithmetic progressions of four
positive integers occur as the coefficients of a reducible cubic? To
exclude scalar multiples, we require the coefficients to have greatest
common divisor one. More precisely, write $\N=\{1,2,\ldots\}$ and put
\begin{equation}\label{eq:poly}
 A_{a,d}(x)=ax^3+(a+d)x^2+(a+2d)x+a+3d
 \qquad (a,d\in\N).
\end{equation}
For each $d$, a \emph{solution} is a positive integer $a$ coprime to $d$
for which $A_{a,d}$ is reducible over $\Q$. We call the number of such
values of $a$ the \emph{multiplicity} $M(d)$. Since the content of
$A_{a,d}$ is $\gcd(a,d)$, Gauss's lemma gives the same count over $\Z$.

Kakuma \cite[pp.~14--15]{Kakuma} parametrized the reducible cubics
in~\eqref{eq:poly}, exhibited four solutions for $d=235855985$, and
asked whether any smaller common difference admits four solutions.
We answer this question by exhaustive enumeration.

\begin{theorem}\label{thm:finite}
The least positive integer $d$ with $M(d)\geq4$ is $235855985$.
Exactly nine positive integers $d\leq10^{13}$ satisfy $M(d)=4$,
and none in this range satisfies $M(d)\geq5$.
\end{theorem}

In Theorem~\ref{thm:five} we prove that $M(d_*)=5$ for $d_*=12510879013518157805$.
Whether any common difference admits at least six solutions remains open.

\subsection*{Divisors and multiplicity}
Theorem~\ref{thm:criterion} identifies the solutions for $d$ with
certain unitary divisors of $d$, which we call \emph{admissible}.
This correspondence gives an asymptotic formula for
$\sum_{d\leq X}M(d)$ (Theorem~\ref{thm:asym}) and the finite
bounds used to prove Theorem~\ref{thm:finite}. It also suggests a way
to construct several solutions at once. Infinitely many odd $d$ have
three admissible divisors in the ratio $13:17:29$
(Theorem~\ref{thm:triple}). For four or more distinct admissible divisors,
each prescribed ratio pattern occurs for only finitely many $d$
(Theorem~\ref{thm:ratios}). This leaves open the possibility of infinitely many
$d$ with $M(d)\geq4$.

\subsection*{Symmetric coefficient gaps}
How much can the count change if only the two outer gaps remain equal?
In Section~\ref{sec:symmetric} we take the successive differences
between coefficients, in descending order of degree, to be
\[
       Bd,\qquad (B-1)d,\qquad Bd
       \qquad (B\in\Z,\ B\geq2).
\]
Their greatest common divisor is $d$. We denote the corresponding
number of positive leading coefficients $a$ coprime to $d$ by $M_B(d)$,
again requiring the cubic to be reducible over $\Q$.

For every fixed $d$ and every $N\in\N$, the set of $B$ with
$M_B(d)\geq N$ contains an infinite arithmetic progression
(Theorem~\ref{thm:symunbounded}). Thus one can make the multiplicity
arbitrarily large while keeping the gap ratio $1:(1-1/B):1$
arbitrarily close to $1:1:1$. At $d=1$, the least $B$ giving at
least six solutions is $163$, and $M_{163}(1)=6$
(Proposition~\ref{prop:sixsym}).

For each fixed $B\geq2$, the function $d\mapsto M_B(d)$ is unbounded
if and only if $d\mapsto M(d)$ is unbounded
(Proposition~\ref{prop:comparison}). For the separate choice of gaps
$d,3d,d$, we obtain equality of the two counts for every $d$
(Proposition~\ref{prop:preserve}).

\section{A unitary-divisor criterion}\label{sec:criterion}

Write $g_k=\gcd(k,2)$ for $k\in\N$. A positive divisor $k$ of $d$ is
\emph{unitary} if $\gcd(k,d/k)=1$. Equivalently, each prime power
in the factorization of $d$ lies entirely in $k$ or entirely in $d/k$.

\begin{theorem}\label{thm:criterion}
For every $d\in\N$, $M(d)$ equals the number of unitary divisors $k$
of $d$ for which there exists an integer $s$ satisfying
\begin{equation}\label{eq:square}
 s^2=2g_k\frac{d}{k}-k^2,\qquad
 s>k,\qquad s\equiv k\pmod 2,\qquad
 \gcd\left(\frac{s-k}{2},k\right)=1.
\end{equation}
We call these divisors \emph{admissible}. Each satisfies $k^3<g_kd$,
and $d/k$ is odd with all its prime factors congruent to $1$ modulo $4$.
\end{theorem}

\begin{proof}
A cubic over $\Q$ is reducible if and only if it has a rational root.
The identity
\[
 A_{a,d}(x)=a(x+1)(x^2+1)+d(x^2+2x+3)
\]
shows that every real root is less than $-1$, since $x^2+2x+3>0$. Write a rational root
in lowest terms as $-v/u$, where $v>u\geq1$, and set $k=v-u$.
Substitution gives the parametrization of \cite[p.~14]{Kakuma} in the form
\begin{equation}\label{eq:ratio}
 \frac{a}{d}=\frac{u(k^2+2u^2)}{k(k^2+2ku+2u^2)}.
\end{equation}

Let $P=u(k^2+2u^2)$ and $F=k(k^2+2ku+2u^2)$. If an odd prime $p$
divides both, then $p\nmid uk$. Indeed, if $p\mid u$, then
$F\equiv k^3\not\equiv0\pmod p$, and if $p\mid k$, then
$P\equiv2u^3\not\equiv0\pmod p$. Hence $p$ divides both quadratic
factors and therefore their difference $2ku$, a contradiction.
If $k$ is odd, $F$ is odd. If $k$ is even, $u$ is odd,
$P\equiv2\pmod4$, and $4\mid F$. Thus $\gcd(P,F)=g_k$, and
primitivity gives
\begin{equation}\label{eq:param}
 a=\frac{u(k^2+2u^2)}{g_k},\qquad
 d=\frac{k(k^2+2ku+2u^2)}{g_k}.
\end{equation}

Conversely, for coprime $u,k\in\N$, these formulas give coprime
positive integers $a,d$ and the factorization
\begin{equation}\label{eq:factor}
 A_{a,d}(x)=\frac{ux+u+k}{g_k}
 \left[(k^2+2u^2)x^2+2k^2x+3k^2+4ku+2u^2\right].
\end{equation}
Every coefficient in brackets is divisible by $g_k$. Before division
by $g_k$, the quadratic factor has discriminant
\[
 -8(k^4+2k^3u+4k^2u^2+4ku^3+2u^4)<0.
\]
Thus the rational root is unique. It determines $u$ and $k$, so
distinct coprime pairs $(u,k)$ give distinct pairs $(a,d)$.

Put $Q=d/k=((u+k)^2+u^2)/g_k$. For odd $k$ the two squares have
opposite parity. For even $k$ their sum is $2$ modulo $4$.
In both cases $Q$ is odd. If an odd prime $p$ divides $k$, then
$g_k Q\equiv2u^2\not\equiv0\pmod p$. This proves $\gcd(k,Q)=1$.
The inequality $k^3<g_kd$ follows
from~\eqref{eq:param}.

Now suppose $p$ is a prime divisor of $Q$. Then $p$ is odd, and
$p\nmid u$ since $\gcd(k,u)=1$. Reducing $(u+k)^2+u^2$ modulo $p$
gives $((u+k)/u)^2\equiv-1\pmod p$. Thus $(u+k)/u$ has order four
modulo $p$, so $p\equiv1\pmod4$.

Finally, set $s=2u+k$ to obtain~\eqref{eq:square}.
Conversely, those conditions give a positive integer $u=(s-k)/2$
coprime to $k$, and~\eqref{eq:param} recovers the prescribed $d$.
The positive square root $s$ is unique for each $k$. This proves the
claimed correspondence.
\end{proof}

\section{Prime factors and an infinite family}\label{sec:primes}

Let $\omega_1(d)$ be the number of distinct prime factors of $d$
congruent to $1$ modulo $4$. Write
\begin{equation}\label{eq:decomp}
 d=b\prod_{j=1}^{r}q_j,\qquad
 q_j=p_j^{e_j},\qquad p_j\equiv1\pmod4,\qquad r=\omega_1(d),
\end{equation}
where the $p_j$ are distinct and $b$ contains the remaining prime powers.

\begin{theorem}\label{thm:bound}
If $r=0$, then $M(d)=0$. If $r\geq1$, then $M(d)\leq 2^{r-1}$.
In particular, $M(d)\geq5$ requires at least four distinct prime
factors of $d$ congruent to $1$ modulo $4$.
\end{theorem}

\begin{proof}
For any solution, $Q=d/k>1$ by~\eqref{eq:param}. Hence
Theorem~\ref{thm:criterion} places each admissible divisor among
\begin{equation}\label{eq:subsets}
 k_S=b\prod_{j\in S}q_j,\qquad S\subsetneq\{1,\ldots,r\}.
\end{equation}
There are no such subsets when $r=0$. For $r\geq1$, put
$g=\gcd(d,2)$. Since $Q$ is odd, every admissible $k$ has the
parity of $d$, so $g_k=g$ and $b\geq g$. For complementary subsets
$S,S^c$ we have $k_Sk_{S^c}=bd$. If both divisors were admissible,
we would have
\[
 bd=k_Sk_{S^c}<(gd)^{2/3}<gd\leq bd,
\]
since $d>1$. Thus each of the $2^{r-1}$ complementary pairs of
subsets contributes at most one admissible divisor.
\end{proof}

\begin{corollary}\label{cor:three}
For any three admissible divisors of $d$, the union of the corresponding
subsets in~\eqref{eq:subsets} is a proper subset of $\{1,\ldots,r\}$.
\end{corollary}
\begin{proof}
If the union were the whole set, the product of the three divisors
would be at least $b^2d\geq gd$, where $g=\gcd(d,2)$. Each divisor
is strictly less than $(gd)^{1/3}$.
\end{proof}

\begin{corollary}\label{cor:prime}
For a prime power $d=p^e$ with $e\geq1$, we have $M(d)=1$ if
$2d-1$ is a square, and $M(d)=0$ otherwise.
\end{corollary}
\begin{proof}
The only unitary divisors are $1$ and $d$, and $d/k>1$ excludes
$k=d$. For $k=1$, condition~\eqref{eq:square} reduces to
$s^2=2d-1$. If $2d-1$ is a square, its positive square root is odd
and exceeds $1$.
\end{proof}

For example, $M(13)=1$ and $M(17)=0$. The smallest common difference
admitting a solution is $5$, with $A_{3,5}(x)=(x+2)(3x^2+2x+9)$.

\begin{proposition}\label{prop:pell}
There are infinitely many positive integers $d$ with $M(d)\geq2$.
\end{proposition}

\begin{proof}
We make $1$ and $5$ admissible simultaneously. By~\eqref{eq:square}
it suffices to find positive odd integers $s,t$ satisfying
\begin{equation}\label{eq:pell}
 s^2-5t^2=124,\qquad t>5,\qquad 5\nmid t.
\end{equation}
Indeed, set $d=(s^2+1)/2=5(t^2+25)/2$. Then $u=(s-1)/2$ and
$u'=(t-5)/2$ are positive, with $\gcd(u',5)=1$.
The pair $(23,9)$ gives $d=265$. Multiplication of $s+t\sqrt5$ by
$(9+4\sqrt5)^5$ acts by
\begin{equation}\label{eq:pellrec}
 \begin{pmatrix}s\\t\end{pmatrix}\longmapsto
 \begin{pmatrix}930249&2080100\\416020&930249\end{pmatrix}
 \begin{pmatrix}s\\t\end{pmatrix}.
\end{equation}
The multiplier has norm one. The matrix is congruent to $I$ modulo $2$
and to $-I$ modulo $5$, so the iterates preserve oddness and the
conditions in~\eqref{eq:pell}. Since $s$ increases strictly, they give
infinitely many distinct $d$.
\end{proof}

\section{The summatory function}\label{sec:asymptotic}

We count all solutions $(a,d)$ with $d\leq X$ by setting
\begin{equation}\label{eq:N}
 N(X)=\sum_{1\leq d\leq X}M(d)\qquad(X\geq1).
\end{equation}

\begin{theorem}\label{thm:asym}
As $X\to\infty$,
\begin{equation}\label{eq:asym}
 N(X)=CX^{2/3}+O(X^{1/2}),\qquad
 C=\frac{4+2\cdot2^{2/3}}{2\pi^2}
 \int_0^\infty\frac{dt}{(1+2t+2t^2)^{2/3}}.
\end{equation}
In particular, the set of common differences $d$ with $M(d)>0$ has
natural density zero.
\end{theorem}

\begin{proof}
Put $F(k,u)=k(k^2+2ku+2u^2)$. For $T\geq1$ and $x>0$, define
\begin{equation}\label{eq:f}
 f_T(x)=
 \begin{cases}
 \tfrac12\left(\sqrt{2T/x-x^2}-x\right),&0<x\leq T^{1/3},\\
 0,&x>T^{1/3}.
 \end{cases}
\end{equation}
The vertical section at $k$ of the region $F(k,u)\leq T$ in the
positive quadrant is $0<u\leq f_T(k)$. Its area, integrated over all
$k>0$, is $AT^{2/3}$. Indeed, the substitution $u=kt$ has Jacobian $k$
and gives
\begin{equation}\label{eq:area}
 A=\frac12\int_0^\infty(1+2t+2t^2)^{-2/3}\,dt.
\end{equation}
The integrand is $O(t^{-4/3})$ at infinity.

Let $L(T)$ count the positive integer pairs in the region and $L_o(T)$
those with $k$ odd. Taking the floor of each height costs $O(T^{1/3})$
in either count. The function $f_T$ is nonincreasing and satisfies
$f_T(x)\leq\sqrt{T/(2x)}$. For $h=1,2$, comparison with the integral
on $[1,\infty)$ gives
\[
 0\leq h\sum_{j\geq0}f_T(1+jh)-\int_1^\infty f_T(x)\,dx
 \leq h f_T(1).
\]
Both the right-hand side and $\int_0^1 f_T(x)\,dx$ are $O(T^{1/2})$.
Consequently,
\begin{equation}\label{eq:lattice}
 L(T)=AT^{2/3}+O(T^{1/2}),\qquad
 L_o(T)=\tfrac12 AT^{2/3}+O(T^{1/2}).
\end{equation}

Let $B(T)$ and $B_o(T)$ denote the corresponding counts with
$\gcd(k,u)=1$. Since $F$ is homogeneous of degree three, M\"obius
inversion gives
\[
 B(T)=\sum_{m\leq T^{1/3}}\mu(m)L(T/m^3),\qquad
 B_o(T)=\sum_{\substack{m\leq T^{1/3}\\m\ \mathrm{odd}}}
          \mu(m)L_o(T/m^3).
\]
In the second sum every common divisor of $k$ and $u$ is odd.
The errors in~\eqref{eq:lattice} sum to $O(T^{1/2})$ because
$\sum_{m\geq1}m^{-3/2}$ converges. Extending the sums in the main
terms to infinity costs $O(T^{1/3})$. The Euler products give
\[
 \sum_{m\geq1}\frac{\mu(m)}{m^2}=\frac6{\pi^2},\qquad
 \sum_{m\ \mathrm{odd}}\frac{\mu(m)}{m^2}=\frac8{\pi^2}.
\]
Hence the leading coefficients of $T^{2/3}$ in $B_o(T)$ and
$B(T)-B_o(T)$ are $4A/\pi^2$ and $2A/\pi^2$, respectively.
By~\eqref{eq:param}, the bound on $F$ is $X$ for odd $k$ and
$2X$ for even $k$. Thus
\[
 N(X)=B_o(X)+B(2X)-B_o(2X),
\]
which proves~\eqref{eq:asym}. At most $N(X)=O(X^{2/3})$
positive integers $d\leq X$ admit a solution.
\end{proof}

\section{Exhaustive enumeration}\label{sec:enumeration}

\begin{proof}[Proof of Theorem~\ref{thm:finite}]
Fix an integer $D\geq1$. We first enumerate by $k$. Since $u\geq1$
and $g_k\leq2$, it suffices to take $k\geq1$ satisfying
\begin{equation}\label{eq:cut}
 k(k^2+2k+2)\leq2D.
\end{equation}
For each such $k$, put $z=2\lfloor g_kD/k\rfloor-k^2$.
Discard $k$ if $z<0$. Otherwise the exact range is
\begin{equation}\label{eq:upper}
 1\leq u\leq\left\lfloor
 \frac{\lfloor\sqrt z\rfloor-k}{2}\right\rfloor,\qquad \gcd(k,u)=1.
\end{equation}
An upper bound below $1$ gives an empty range. Indeed, the condition
$F(k,u)\leq g_kD$ is equivalent to
\[
 k^2+2ku+2u^2\leq\lfloor g_kD/k\rfloor
 \quad\Longleftrightarrow\quad (2u+k)^2\leq z.
\]
The expression on the left of the inequality is integral, which
justifies taking the floor of the quotient. The bound in~\eqref{eq:upper}
therefore requires only integer division and an integer square root.
For each pair, we record $d=F(k,u)/g_k$ and sort the resulting list.
By Theorem~\ref{thm:criterion}, the number of occurrences of $d$ is $M(d)$.

For a second enumeration, put $v=u+k$. Since $k/g_k\geq1$, we have
$d\geq v^2+u^2>v^2$. For each $2\leq v\leq\lfloor\sqrt D\rfloor$,
we treat the two parities of $k$ separately and find the largest $k<v$
of the chosen parity, if one exists, for which
\begin{equation}\label{eq:second}
 k\bigl(v^2+(v-k)^2\bigr)\leq g_kD.
\end{equation}
The derivative of the left-hand side with respect to $k$ is
$3k^2-4vk+2v^2>0$. With $g_k$ fixed, binary search therefore gives
the upper limit. We enumerate all positive $k$ of the chosen parity
up to this limit, retaining those with $\gcd(v,k)=1$. This procedure
uses neither bound~\eqref{eq:cut} nor bound~\eqref{eq:upper}.

\begin{table}[!htb]
\centering
\caption{Numbers of common differences with $M(d)=m$. The last row
counts pairs $(a,d)$.}\label{tab:counts}
\begin{tabular}{rrrr}
\toprule
$m$ & $d\leq235855985$ & Odd $d\leq10^{13}$ & Even $d\leq10^{13}$\\
\midrule
1 & 298251 & 207995139 & 164621992\\
2 & 1057 & 78902 & 36277\\
3 & 30 & 455 & 110\\
4 & 1 & 8 & 1\\
$\geq5$ & 0 & 0 & 0\\
\midrule
Total pairs $(a,d)$ & 300459 & 208154340 & 164694880\\
\bottomrule
\end{tabular}
\end{table}

For $D=10^{13}$ the two enumerations give identical sorted lists of
$372\,849\,220$ entries. Table~\ref{tab:counts} gives the distribution.
The common differences $d\leq10^{13}$ with $M(d)=4$ are
\[
 \begin{gathered}
 235855985,\quad317138485,\quad608900305,\\
 78155753845,\quad103114048505,\quad513409896805,\\
 922886066050,\quad2795067674645,\quad9356795484205.
 \end{gathered}
\]
Only the first entry occurs in the range $d\leq235855985$.
Table~\ref{tab:witness} gives its four solutions. No $d$ in the full
range has multiplicity at least five.
\end{proof}

\begin{table}[!htb]
\centering
\caption{All four solutions for $d=235855985=5\cdot29\cdot41\cdot97\cdot409$.}
\label{tab:witness}
\begin{tabular}{rrrr}
\toprule
$k$ & $u$ & $v$ & $a$\\
\midrule
5 & 4854 & 4859 & 228733377078\\
29 & 2002 & 2031 & 16049731698\\
205 & 649 & 854 & 573993123\\
409 & 292 & 701 & 98640228\\
\bottomrule
\end{tabular}
\end{table}

\begin{figure}[ht]
\centering\includegraphics[width=.88\linewidth]{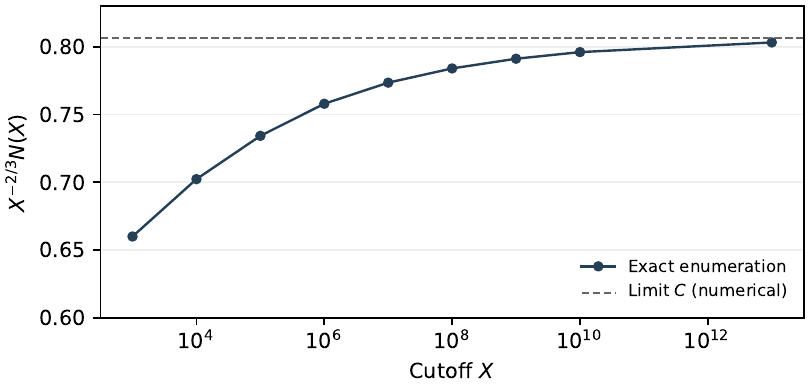}
\caption{Exact cumulative counts normalized by $X^{2/3}$, compared with the numerical value $C\simeq0.80658$. The curve is illustrative; the asymptotic statement is proved analytically.}\label{fig:asym}
\end{figure}

Figure~\ref{fig:asym} compares $N(X)/X^{2/3}$ with the constant $C$
in Theorem~\ref{thm:asym}. At $X=10^{13}$ we have
$N(X)/X^{2/3}\approx0.80328$, while $C\approx0.80658$.
\FloatBarrier

\section{Infinitely many common differences with at least three solutions}
\label{sec:elliptic}

Proposition~\ref{prop:pell} fixes two admissible divisors. To obtain
three, we prescribe their ratios and allow their common scale to vary.

\begin{theorem}\label{thm:triple}
Infinitely many odd positive integers $d$ have three admissible
divisors in the ratio $13:17:29$. In particular, $M(d)\geq3$ for
all these $d$.
\end{theorem}

\begin{proof}
For $d_0=32045$, the pairs $(k,s)=(13,69),(17,59),(29,37)$
satisfy~\eqref{eq:square}. Put $(\ell_1,\ell_2,\ell_3)=(13,17,29)$,
$K=\ell_1\ell_2\ell_3=6409$, and $T_0=2d_0=64090$. Consider the equations
\begin{equation}\label{eq:triple-square}
 z_i^2=T/\ell_i-\ell_i^2,\qquad 1\leq i\leq3,
\end{equation}
over $\Q$. The denominators will determine a common scale $h$
for the divisors $k_i=h\ell_i$.

\smallskip
\noindent\emph{An elliptic curve and a point of infinite order.}
Multiplying the three equations and putting $X=KT$ and
$Y=K^2z_1z_2z_3$ gives an elliptic curve
\begin{equation}\label{eq:triple-elliptic}
 E\colon\quad Y^2=\prod_{i=1}^3(X-e_i),\qquad e_i=K\ell_i^3.
\end{equation}
The roots $14080573$, $31487417$, $156309101$ are distinct.
The initial solution gives $P=(410752810,6187046351187)\in E(\Q)$.
Write the cubic in~\eqref{eq:triple-elliptic} as $X^3+AX^2+BX+C$. The tangent
formula gives
\[
 X(2P)=\frac{15494311782509912197}{90753972516}
\]
in lowest terms. The denominator is divisible by $37$.
The change $(\widetilde X,\widetilde Y)=(9X+3A,27Y)$ gives a short
Weierstrass equation with integral coefficients. Since
$\widetilde X(2P)$ is nonintegral, the Nagell--Lutz theorem
\cite[Ch.~VIII, Cor.~7.2]{Silverman} implies that $P$ has infinite order.

Alternatively, the roots are distinct modulo $5$ and $11$, so both
primes give good reduction. Modulo $5$ we have $\overline P=(0,2)$ and
$2\overline P=(2,0)$, giving order $4$. Modulo $11$ we have
$\overline P=(6,9)$ and $2\overline P=(6,2)=-\overline P$, giving
order $3$. If $P$ were torsion, $4$ would divide its order, but the
$2$-primary subgroup of $\langle P\rangle$ would inject under reduction
at $11$ \cite[Ch.~VII, Prop.~3.1(b)]{Silverman}, a contradiction.

\smallskip
\noindent\emph{Recovering the three square conditions.}
Write $f(X)=\prod_{i=1}^3(X-e_i)$ and let $[b]$ denote the class of
$b\in\Q^\times$ modulo squares. If a nonvertical line
$Y=L(X)$ meets $E$ at three points with abscissae $x_1,x_2,x_3$,
counted with multiplicity, then
\[
 f(X)-L(X)^2=\prod_{j=1}^3(X-x_j),\qquad
 \prod_{j=1}^3(x_j-e_i)=L(e_i)^2.
\]
Apply this first to the tangent through $P,P,-2P$, and then to
the line through $mP,2P,-(m+2)P$ for each positive odd $m$.
Since $P$ has infinite order, both lines are nonvertical, and
none of the indicated points belongs to $E[2]$. Reflection
preserves the abscissa. Evaluating the tangent identity at $e_i$
therefore shows that $X(2P)-e_i$ is a square. Induction using
the secant identity gives
\[
 [X((2n+1)P)-e_i]=[X(P)-e_i]=[K\ell_i]
 \qquad (n\geq 0,\ 1\leq i\leq 3).
\]
Here $X(P)-e_i=K\ell_i z_{i,0}^2$, where
$(z_{1,0},z_{2,0},z_{3,0})=(69,59,37)$.
Taking $X=X((2n+1)P)$ and $T=X/K$ gives
$(X-e_i)/(K\ell_i)=T/\ell_i-\ell_i^2$, so
all three conditions in~\eqref{eq:triple-square} hold simultaneously.

\smallskip
\noindent\emph{Positivity and primitivity.}
Let $S=\{2,13,17,29\}$. Embed $E(\Q)$ diagonally in the group
\[
 G=E(\mathbb R)\times\prod_{p\in S}E(\Q_p).
\]
This is a compact metrizable group by projectivity of $E$ and local
compactness of the fields. Choose strictly increasing positive
integers $m_j$ such that $2m_jP$ converges in $G$. Then
\[
 n_j=m_{2j}-m_j\geq j,\qquad
 2n_jP\longrightarrow O,\qquad R_j=(2n_j+1)P\longrightarrow P.
\]
Write $T=X(R_j)/K$ and $f_i(T)=T/\ell_i-\ell_i^2$. At $P$ we have
$T_0=64090>2\cdot29^3$ and $f_i(T_0)=z_{i,0}^2$. Hence for all sufficiently
large $j$, continuity gives
\[
 T>2\cdot29^3,\qquad f_i(T)\in\Z_p\quad(p\in S),\qquad
 f_i(T)\in\Z_p^\times\quad(p\mid 2\ell_i).
\]
Choose the positive rational square roots $z_i$ of $f_i(T)$.
Only the abscissa of $R_j$ is used, so the sign of the product
$z_1z_2z_3$ relative to $Y(R_j)$ is immaterial.
Put $w_i=(z_i-\ell_i)/2>0$. At $2$, both $z_i$ and $\ell_i$
are odd, and at each odd prime in $S$ the $z_i$ are integral.
Thus all $w_i$ are integral at every prime in $S$ and $w_i$ is
a unit at $\ell_i$ since $z_i$ is a unit there.

Normalize each valuation by $v_p(p)=1$.
For $p\notin S$ the $w_i$ are integral if $v_p(T)\geq0$.
If $v_p(T)<0$, then
\[
 v_p(w_i)=v_p(z_i)=\tfrac12v_p(T)<0
\]
for every $i$, since $2$ and the $\ell_i$ are units.
Thus all three $w_i$ have the same positive reduced denominator $h$,
with $\gcd(h,2K)=1$. Set $u_i=hw_i$ and $k_i=h\ell_i$.
Reduction to lowest terms gives $\gcd(u_i,h)=1$, and the unit
condition gives $\gcd(u_i,\ell_i)=1$. Hence $\gcd(u_i,k_i)=1$.
All three $k_i$ are odd, so~\eqref{eq:param} gives the same odd integer
\begin{equation}\label{eq:triple-d}
 d=k_i(k_i^2+2k_i u_i+2u_i^2)=h^3T/2.
\end{equation}
The three distinct divisors give $M(d)\geq3$ by Theorem~\ref{thm:criterion}.

Since $n_j\geq j$, there are infinitely many distinct positive odd multiples among
the $R_j$. Their abscissae are distinct because $P$ has infinite
order and two points with the same abscissa differ at most by sign.
A bound on $d$ would bound $h$ by the lower bound on $T$, leaving
only finitely many possibilities for $T=2d/h^3$. This proves the
assertion.
\end{proof}

For example, applying the construction to $R=5P$ gives
\[
 h=38221938840353486580998951399960985800194987670411871973.
\]
The resulting $d$ has $175$ decimal digits. The accompanying
calculation records the three pairs $(k_i,u_i)$ and the corresponding
leading coefficients, from which one can verify primitivity and the
root conditions by integer arithmetic. This example gives a lower
bound $M(d)\geq3$.

\section{Finiteness for four or more divisors in fixed ratios}\label{sec:ratios}

Adding a fourth square condition to~\eqref{eq:triple-square} changes the
genus of the curve that parametrizes the simultaneous solutions.

\begin{theorem}\label{thm:ratios}
Fix $r\geq4$ distinct positive integers $\ell_1,\ldots,\ell_r$.
Only finitely many positive integers $d$ admit a positive integer $h$
for which all $k_i=h\ell_i$ are admissible divisors of $d$.
Consequently, only finitely many $d$ realize any prescribed rational
ratios among $r$ distinct admissible divisors.
\end{theorem}

\begin{proof}
All admissible divisors have the parity of $d$, since $d/k_i$ is
odd. Write $g=\gcd(d,2)$, $k_i=h\ell_i$, $T=2gd/h^3$ and
$z_i=s_i/h$. By~\eqref{eq:square},
\[
 z_i^2=f_i(T),\qquad
 f_i(T)=T/\ell_i-\ell_i^2=\frac{T-\ell_i^3}{\ell_i},\qquad 1\leq i\leq r.
\]
Let $C_r$ be the smooth projective curve over $\Q$ with
function field
\[
 \Q(C_r)=\Q(T)(\sqrt{f_1},\ldots,\sqrt{f_r}).
\]
Over $\overline{\Q}(T)$ the classes of the $f_i$ modulo
squares are independent. Indeed, the valuation at $T=\ell_j^3$ of
$\prod_i f_i^{\epsilon_i}$ is $\epsilon_j$ for every $j$.
For $\epsilon_i\in\{0,1\}$, a square product therefore forces
all $\epsilon_i=0$.
Thus the extension has degree $2^r$ even after extension of the
constant field to $\overline{\Q}$. In particular $C_r$ is
geometrically integral.

Compute ramification over $\overline{\Q}$. At $T=\ell_j^3$
only $f_j$ has a simple zero, and every other $f_i$ is a square
unit in the completed local field. At infinity use $q=1/T$.
All $f_i$ have a simple pole, but
\[
 \frac{f_i}{f_1}=\frac{\ell_1}{\ell_i}
                  \frac{1-\ell_i^3 q}{1-\ell_1^3 q}
\]
is a square in $\overline{\Q}[[q]]^\times$ because its
constant term is nonzero. The local extension is therefore obtained
by adjoining $\sqrt q$ alone. All $r+1$ branch values have
ramification index $2$, and there is no other ramification.
Each contributes $2^{r-1}$ to the ramification divisor. By
Riemann--Hurwitz,
\[
 2G_r-2=-2\cdot2^r+(r+1)2^{r-1},
\]
so the genus is
\begin{equation}\label{eq:genus}
 G_r=1+2^{r-2}(r-3).
\end{equation}
For $r\geq4$ this genus exceeds one, so $C_r(\Q)$ is finite
by Faltings' theorem \cite{Faltings}. See also
\cite{LV} for a proof using $p$-adic period mappings. The points arising from admissible
solutions are in the smooth affine locus, since $s_i>k_i$ gives
$z_i\ne0$ for all $i$.

For any such point,
\[
 \frac{z_i-\ell_i}{2}=\frac{u_i}{h},\qquad
 \gcd(u_i,h)=1
\]
because $h\mid k_i$ and $\gcd(u_i,k_i)=1$. Thus the positive
reduced denominator of any of these fractions determines $h$.
Then $g=\gcd(h\ell_i,2)$ and $d=h^3T/(2g)$ are determined as well.
Finally, normalize a rational ratio pattern to a vector of positive
integers with greatest common divisor one. If $k_i=h\ell_i$ are
integers, a B\'ezout relation among the $\ell_i$ shows that $h$
is an integer. This proves both assertions.
\end{proof}

\begin{remark}
For $r=2,3,4,5$ the genera in~\eqref{eq:genus} are $0,1,5,17$,
respectively.
If three distinct divisors $k_1,k_2,k_3$ themselves are fixed,
their parities must agree. Put $K'=k_1k_2k_3$ and
$g=\gcd(k_1,2)$. Equation~\eqref{eq:square} gives an integral point
\[
 X=2gK'd,\qquad Y=(K')^2s_1s_2s_3,\qquad
 Y^2=\prod_{i=1}^3(X-K'k_i^3).
\]
The roots are distinct. Siegel's theorem on integral points
\cite[Ch.~IX, Cor.~3.2.1]{Silverman} therefore gives only finitely many such $d$.
The common scale in Theorem~\ref{thm:triple} must therefore vary.
By Theorem~\ref{thm:ratios}, any infinite family of distinct $d$ with
$M(d)\geq4$ would require infinitely many different ratios among
the chosen quadruples of admissible divisors.
\end{remark}

\section{Five solutions and the search for six in the arithmetic-progression family}
\label{sec:records}

Theorem~\ref{thm:ratios} fixes the ratios among several admissible
divisors and counts the possible common differences. Here we fix a
common difference and determine all its admissible divisors.

\subsection{A common difference of multiplicity five}\label{sec:exact-five}

\begin{theorem}\label{thm:five}
For $d_*=12510879013518157805$ we have $M(d_*)=5$.
\end{theorem}

\begin{proof}
The prime factorization of $d_*$ is
\[
 d_*=5\cdot13\cdot17\cdot29\cdot41\cdot73\cdot109\cdot229\cdot421\cdot12413.
\]
All $2^{10}$ divisors are odd and unitary. By Theorem~\ref{thm:criterion},
for each divisor $k$ it suffices to test whether an integer $s$ satisfies
\[
 s^2=2d_*/k-k^2,\quad s>k,\quad s\equiv1\pmod2,\quad
 \gcd\left(\frac{s-k}{2},k\right)=1.
\]
Setting $u=(s-k)/2$ and computing $a$ by~\eqref{eq:param}
gives exactly the following five rows.
\begin{center}
\small
\begin{tabular}{rrrr}
\toprule
$k$ & $u$ & $v=u+k$ & $a$\\
\midrule
508933 & 3242179 & 3751112 & 69001551801001270209\\
798065 & 2372074 & 3170139 & 28204856188906015098\\
906149 & 2134984 & 3041133 & 21216231357762323592\\
1128361 & 1721761 & 2850122 & 12400330071203059443\\
1253317 & 1517731 & 2771048 & 9376266314725190241\\
\bottomrule
\end{tabular}
\end{center}
Independently, among the $2\,321\,467$ integers $1\leq k<(d_*)^{1/3}$
we select the divisors of $d_*$ without factoring it. For each, binary
search in $u$ for $k((u+k)^2+u^2)=d_*$ gives the same five coprime
pairs in total. For each row we verify $\gcd(a,d_*)=1$,
$u^3 A_{a,d_*}(-v/u)=0$, and all four coefficients in~\eqref{eq:factor}
by integer arithmetic.
\end{proof}

Theorems~\ref{thm:triple} and~\ref{thm:five} give the bounds
\[
 \limsup_{d\to\infty}M(d)\geq3,\qquad \sup_{d\in\N}M(d)\geq5.
\]
By Theorem~\ref{thm:ratios}, the ratios among the five displayed values
of $k$ can occur for only finitely many common differences.

\subsection{Candidates from Pell equations}\label{sec:pell-search}

A sample of Pell orbits, starting from the nine common differences of
multiplicity four in Section~\ref{sec:enumeration} and the divisor pair
$(1,5)$ of Proposition~\ref{prop:pell}, yielded $120$ distinct candidates
in the interval $10^{13}<d\leq10^{60}$. The $31$ candidates with
$d\leq10^{27}$ were factored completely, and each had $M(d)=2$. The remaining
factorizations were partial, so this calculation gives no upper bound
on the multiplicities of those candidates.

\subsection{Two restricted searches for six solutions}\label{sec:restricted}

\subsubsection{Common differences of the form \texorpdfstring{$Cz$}{Cz}}
Take $C=d_*$ or $C=d_*/p$ for a prime $p\mid d_*$, and let $z$ be
an odd prime power coprime to $C$ with $1<z\leq10^{12}$.
A unitary divisor of $Cz$ contains either all of $z$ or none of it.
It therefore has the form $k$ or $kz$ for some $k\mid C$.

For a divisor of the first form, put $Q=C/k$. Enumerate the odd
integers $s>k$ satisfying
\[
 s^2\equiv-k^2\pmod Q,\qquad s^2+k^2\leq2Q\cdot10^{12}.
\]
For each prime $p\mid Q$, multiply the two square roots of $-1$
modulo $p$ by $k$. Since $Q$ is squarefree, the Chinese remainder
theorem gives all classes of $s$ modulo $Q$. Recover
$z=(s^2+k^2)/(2Q)$ and check the bounds and coprimality conditions.

For the second form we have $s^2+(kz)^2=2C/k$. In $\Z[i]$ multiply
$1+i$ by one of the two conjugate Gaussian primes above each prime
dividing $C/k$. Unique factorization gives all primitive representations
up to units and conjugation. As $s>kz$, divide the smaller absolute
coordinate by $k$ and test each integral quotient $z$ as above.

Across the eleven choices of $C$, the two forms yield $1\,240\,302$
distinct pairs $(C,z)$ with at least one admissible divisor before
the restriction to prime powers. For each pair, at most five admissible
divisors of these forms occur. Every pair with five gives $Cz=d_*$.

Of the $338\,463$ pairs with $z$ an odd prime power, $338\,452$ give
multiplicity one, one gives multiplicity two, and ten give multiplicity
five. This excludes multiplicity six or higher in the specified
prime-power range. When $z$ has two or more distinct prime factors,
a unitary divisor may contain just part of $z$, so the two forms can
miss admissible divisors.

\subsubsection{Restricting the prime factors}
Let
\[
 \begin{aligned}
 \mathcal P=\{&5,13,17,29,37,41,53,61,73,89,97,101,109,113,\\
              &137,149,157,229,421,12413\}.
 \end{aligned}
\]
Take all squarefree $Q>1$ that are products of at most eight primes in
$\mathcal P$. For each such $Q$, choose one Gaussian prime above each
prime factor and form their product. Up to units and conjugation this
gives all primitive Gaussian integers of norm $Q$. Order the absolute
coordinates as $v>u>0$ and put $k=v-u$. Since $Q$ is odd, $k$ is odd.
Retain a pair if every prime factor of $k$ belongs to $\mathcal P$
and is coprime to $Q$. We allow arbitrary exponents in $k$.
Then $d=kQ$ by~\eqref{eq:param}.

The C++ program uses integer arithmetic to examine $22\,617\,544$ Gaussian products
and obtains $17\,656$ distinct pairs $(u,k)$. Grouping the pairs by $d$
gives the following distribution.
\begin{center}
\begin{tabular}{lrrrrr}
\toprule
Pairs per $d$ & 1 & 2 & 3 & 4 & 5\\
\midrule
Number of distinct $d$ & 16766 & 409 & 21 & 1 & 1\\
\bottomrule
\end{tabular}
\end{center}
The groups of size four and five correspond to $513409896805$ and
$d_*$, respectively. All five solutions for $d_*$ occur in this count,
as one can check against Theorem~\ref{thm:five}. For other $d$, further
solutions may lie outside the prescribed range of $Q$ and $k$.
Neither restricted search yields a common difference with six solutions.

\section{Symmetric coefficient gaps}\label{sec:symmetric}

We now allow the middle coefficient gap to differ from the two equal
outer gaps. The ratios here refer to successive differences between
coefficients. In Section~\ref{sec:ratios} they referred to admissible
divisors of a single common difference.

For coprime $a,d\in\N$ and an integer $B\geq2$, put
\[
 P_{a,d,B}(x)=ax^3+(a+Bd)x^2+\bigl(a+(2B-1)d\bigr)x+a+(3B-1)d.
\]
The three gaps $Bd,(B-1)d,Bd$ have greatest common divisor $d$,
so the content of $P_{a,d,B}$ is $\gcd(a,d)=1$. Let $M_B(d)$ count
the positive integers $a$ coprime to $d$ for which $P_{a,d,B}$ is
reducible over $\Q$.

With $d$ fixed we can make $M_B(d)$ arbitrarily large by varying $B$
(Theorem~\ref{thm:symunbounded}). With $B$ fixed, the question of
unboundedness as $d$ varies is equivalent to the same question for $M$
(Proposition~\ref{prop:comparison}). Both results follow by pairing
cubics from the two families that have the same rational root.

\subsection{Parametrization by the rational root}\label{sec:roots}

Every real root of a cubic $\sum_{j=0}^3 c_jx^j$ with
$0<c_3<c_2<c_1<c_0$ is less than $-1$. Indeed, the polynomial has
no nonnegative root, and for $0\leq y\leq1$ we have
\[
 \sum_{j=0}^3 c_j(-y)^j=y^2(c_2-c_3y)+(c_0-c_1y)>0.
\]
Write $x=-1-1/t$ with $t>0$ and put $S=1+2t+2t^2$. Then
$P_{a,d,B}(x)=0$ is equivalent to
\[
 \frac ad=F_B(t):=Bt-\frac{(2B-1)t^2}{S}.
\]
Since $4(S-1)\leq S^2$,
\[
 F_B'(t)=B-(2B-1)\frac{S-1}{S^2}
 \geq B-\frac{2B-1}{4}>0.
\]
Thus $F_B$ is strictly increasing on $(0,\infty)$, with $F_B(0)=0$.

For a positive rational $t=u/k$ in lowest terms, set
\[
 \begin{gathered}
 g=\gcd(k,2),\qquad Q=\frac{k^2+2ku+2u^2}{g},\qquad D=kQ,\\
 a_0=\frac{u(k^2+2u^2)}{g},\qquad w=\frac{ku^2}{g}.
 \end{gathered}
\]
By~\eqref{eq:param}, the primitive cubic $A_{a_0,D}$ has root
$-(u+k)/u$, and $\gcd(a_0,D)=1$. Since $a_0=uQ-2w$, the cubic
$P_{a,d,B}$ has the same root precisely when
\begin{equation}\label{eq:symratio}
 \frac ad=F_B(u/k)=\frac{Ba_0+w}{D}
             =\frac{BuQ-(2B-1)w}{kQ}.
\end{equation}
Reduction to lowest terms determines $(a,d)$ uniquely. Conversely,
strict monotonicity of $F_B$ ensures that distinct reduced fractions
$u/k$ give distinct pairs $(a,d)$.

\subsection{Varying \texorpdfstring{$B$}{B} with \texorpdfstring{$d$}{d} fixed}
\label{sec:varyB}

Set $k=d$ in~\eqref{eq:symratio}. The congruence $2B\equiv1\pmod Q$
ensures that $Q$ cancels from the denominator. Its right-hand side
is independent of $u$, so we can impose the congruences for several
prescribed rational roots simultaneously.

\begin{theorem}\label{thm:symunbounded}
For every $d,N\in\N$ there are integers $B_0\geq2$ and $m\geq1$ such that
\[
 M_{B_0+jm}(d)\geq N\qquad\text{for every integer }j\geq0.
\]
In particular, $\sup_{B\geq2}M_B(d)=\infty$ for each $d\in\N$.
\end{theorem}

\begin{proof}
Take $u_i=1+(i-1)d$ for $1\leq i\leq N$ and $k=d$. Then $\gcd(u_i,d)=1$.
Put
\[
 g=\gcd(d,2),\qquad Q_i=\frac{d^2+2du_i+2u_i^2}{g},\qquad
 L=\lcm(Q_1,\ldots,Q_N).
\]
For odd $d$, each $Q_i$ is odd. For even $d$, each $u_i$ is odd, so
$Q_i=d^2/2+du_i+u_i^2$ is again odd. For every odd prime $p\mid d$,
we have $gQ_i\equiv2u_i^2\not\equiv0\pmod p$.

Thus $\gcd(2,L)=\gcd(d,L)=1$. By the Chinese remainder theorem, the
two congruences
\begin{equation}\label{eq:crt}
 2B\equiv1\pmod L,\qquad B\equiv1-d/g\pmod d
\end{equation}
determine a single residue class modulo $dL$. The $Q_i$ need not be
pairwise coprime. For any $B\geq2$ in this class, put
\begin{equation}\label{eq:ai}
 a_i=Bu_i-\frac{2B-1}{Q_i}\cdot\frac{du_i^2}{g}
       \qquad(1\leq i\leq N).
\end{equation}
Both $c_i=(2B-1)/Q_i$ and $d/g$ are integers, so $a_i$ is integral.
By~\eqref{eq:symratio} we have $a_i/d=F_B(u_i/d)>0$.

We claim that $a_i\equiv1\pmod d$. If $d$ is odd, the second term
in~\eqref{eq:ai} is divisible by $d$, giving
$a_i\equiv Bu_i\equiv1\pmod d$. If $d$ is even, both $u_i$ and
$c_i$ are odd. The second term is then congruent to $d/2$
modulo $d$, so~\eqref{eq:crt} gives
\[
 a_i\equiv B-\frac d2\equiv1-d\equiv1\pmod d.
\]
In both cases $\gcd(a_i,d)=1$. Each $P_{a_i,d,B}$ has the rational
root $-(u_i+d)/u_i$, and strict monotonicity gives
$a_1<\cdots<a_N$. Hence $M_B(d)\geq N$. Take $B_0$ to be the least
$B\geq2$ satisfying~\eqref{eq:crt} and set $m=dL$.
\end{proof}

\begin{remark}
The normalized gaps are $1:(1-1/B):1$. For any $\varepsilon>0$,
Theorem~\ref{thm:symunbounded} gives infinitely many $B$ satisfying both
$1/B<\varepsilon$ and $M_B(d)\geq N$. The ratio approaches $1:1:1$,
although the middle gap remains exactly $d$ smaller than either outer gap.
\end{remark}

For example, take $d=1$ and $N=2$. Then $u_1=1$, $u_2=2$, $Q_1=5$,
and $Q_2=13$, so~\eqref{eq:crt} reduces to $B\equiv33\pmod{65}$.
For $B=33$, formula~\eqref{eq:ai} gives $a_1=20$ and $a_2=46$.
We determine all five solutions in Section~\ref{sec:five-sym}.

\subsection{Varying \texorpdfstring{$d$}{d} with \texorpdfstring{$B$}{B} fixed}
\label{sec:fixB}

\begin{proposition}\label{prop:comparison}
Fix an integer $B\geq2$ and let $H=2B(2B-1)$. For all $d,D\in\N$,
\begin{equation}\label{eq:compare}
 M_B(d)\leq\sum_{h\mid H}M(hd),\qquad
 M(D)\leq\sum_{h\mid\gcd(H,D)}M_B(D/h).
\end{equation}
Consequently, $M_B$ is unbounded if and only if $M$ is unbounded.
\end{proposition}

\begin{proof}
For a fixed rational root we track the change in the denominator
in~\eqref{eq:symratio}. Write $A=Ba_0+w$ and let $h=\gcd(A,D)$
be the cancellation factor, so $a=A/h$ and $d=D/h$.
Since $D=kQ$ and $\gcd(k,Q)=1$, we have
\[
 h=\gcd(A,k)\gcd(A,Q).
\]

\smallskip
\noindent\emph{Cancellation with $Q$.}
The congruence $gQ\equiv k^2\pmod u$ and $\gcd(k,u)=1$ imply
$\gcd(u,Q)=1$. Thus $w=(k/g)u^2$ is coprime to $Q$.
Using $A=BuQ-(2B-1)w$, we obtain
\[
 \gcd(A,Q)=\gcd(2B-1,Q).
\]

\smallskip
\noindent\emph{Cancellation with $k$.}
If $g=2$, then $k$ is even and both $u$ and $a_0$ are odd. Hence
$g\mid(u^2-a_0)$ for either value of $g$, and
\[
 w-\frac kg a_0=\frac kg(u^2-a_0)\equiv0\pmod k.
\]
It follows that $A\equiv(B+k/g)a_0\pmod k$. Since $\gcd(a_0,k)=1$,
combining the two calculations gives
\begin{equation}\label{eq:cancel}
 d=D/h,\qquad h=\gcd(k,B+k/g)\gcd(Q,2B-1).
\end{equation}
The first factor divides $2(B+k/g)-(2/g)k=2B$, and the second
divides $2B-1$. Thus $h\mid H$.

\smallskip
\noindent\emph{Counting by either denominator.}
Let $C_B(D,h)$ count the solutions for the common difference $D$ in
the arithmetic-progression family whose cancellation factor is $h$.
Each solution determines a unique reduced fraction $u/k$.
Indeed, for the arithmetic-progression family the function
$a_0/D=t-2t^2/S$ has derivative $1-2(S-1)/S^2\geq1/2$.
For the symmetric-gap family we proved strict monotonicity of $F_B$
in Section~\ref{sec:roots}. Thus we can group the same rational roots
by the reduced denominator $d$ or by the original denominator $D$,
obtaining
\[
 M_B(d)=\sum_{h\mid H}C_B(hd,h),\qquad
 M(D)=\sum_{h\mid\gcd(H,D)}C_B(D,h).
\]
The summands on the left are at most $M(hd)$, and those on the right
are at most $M_B(D/h)$. This proves~\eqref{eq:compare}. Each sum
has at most as many terms as $H$ has positive divisors, so a uniform
bound on either multiplicity gives one on the other.
\end{proof}

\begin{remark}
The choice of $B$ in Theorem~\ref{thm:symunbounded} depends on $N$.
In Proposition~\ref{prop:comparison} we hold $B$ fixed, which bounds
the number of summands independently of $d$ and $D$. Whether $M_B$
is unbounded for a fixed $B$ remains open, as does the corresponding
question for $M$.
\end{remark}

\subsubsection{An exact formula for \texorpdfstring{$B=2$}{B=2}}\label{sec:btwo}
Here $H=12$, so the first inequality of~\eqref{eq:compare} becomes
\[
 M_2(d)\leq M(d)+M(2d)+M(3d)+M(4d)+M(6d)+M(12d).
\]
For odd $d$, only solutions with original denominator $D=d$ or $4d$
contribute to $M_2(d)$. To see this, note first that $3\nmid Q$.
Otherwise $gQ=(k+u)^2+u^2$ would vanish modulo $3$, forcing
$3\mid u$ and $3\mid k$. Thus the second factor in~\eqref{eq:cancel}
is one and the first divides four. Since $Q$ is odd, $D$ and $k$ have the same
$2$-adic valuation. In the following table, write $v=v_2(D)=v_2(k)$
and $k=2^v r$ with $r$ odd. Formula~\eqref{eq:cancel} gives the
following cases.
\begin{center}
\begin{tabular}{ccccc}
\toprule
$v$ & $k$ & $2+k/g$ & $h$ & $v_2(D/h)$\\
\midrule
0 & $r$ & $2+r$ (odd) & 1 & 0\\
1 & $2r$ & $2+r$ (odd) & 1 & 1\\
2 & $4r$ & $2+2r\equiv0\pmod4$ & 4 & 0\\
$\geq3$ & $2^v r$ & $2+2^{v-1}r\equiv2\pmod4$ & 2 & $v-1$\\
\bottomrule
\end{tabular}
\end{center}
Reading the last column first, we see that every solution for $D=d$
or $4d$ contributes when $d$ is odd. For even $d$, the same column
determines a unique original denominator. In full,
\begin{equation}\label{eq:two}
 M_2(d)=
 \begin{cases}
  M(d)+M(4d),&d\text{ odd},\\
  M(d),&d\equiv2\pmod4,\\
  M(2d),&4\mid d.
 \end{cases}
\end{equation}

The middle six columns below give the counts before cancellation.
\begin{center}
\small
\begin{tabular}{rrrrrrrr}
\toprule
$d$ & $M(d)$ & $M(2d)$ & $M(3d)$ & $M(4d)$ & $M(6d)$ & $M(12d)$ & $M_2(d)$\\
\midrule
1 & 0 & 0 & 0 & 0 & 0 & 0 & 0\\
5 & 1 & 1 & 0 & 0 & 0 & 0 & 1\\
32045 & 3 & 0 & 0 & 1 & 0 & 0 & 4\\
157172665 & 3 & 0 & 0 & 2 & 0 & 0 & 5\\
\bottomrule
\end{tabular}
\end{center}
For example, $M(10)=1$, but the solution for $D=10$ has $h=1$ and
retains denominator $10$. Thus the upper bound for $M_2(5)$ is two,
whereas the exact value is one.

To verify the entries, take each divisor $k$ of $D$ with $k^3<gD$,
where $g=\gcd(k,2)$. Completing the square in $gQ=k^2+2ku+2u^2$ gives
\[
 (2u+k)^2=2gD/k-k^2.
\]
If the right-hand side is a square, take its positive square root $s$.
Count a solution precisely when $u=(s-k)/2$ is a positive integer
coprime to $k$.

\subsubsection{Two ways to obtain five solutions}\label{sec:five-sym}

\smallskip
\noindent\emph{Three solutions from one common difference and two from another.}
For $B=2$ and $d=157172665$, the preceding test gives the following
pairs grouped by $D$, with $a=(2a_0+w)/h$.
\begin{center}
\begin{tabular}{rrrrr}
\toprule
$D$ & $h$ & $k$ & $u$ & $a$\\
\midrule
157172665 & 1 & 5 & 3962 & 248851777832\\
157172665 & 1 & 269 & 389 & 332457683\\
157172665 & 1 & 445 & 134 & 70685536\\
628690660 & 4 & 52 & 3451 & 20629415408\\
628690660 & 4 & 404 & 1029 & 640232481\\
\bottomrule
\end{tabular}
\end{center}
Hence $M_2(157172665)=3+2=5$. Cancellation brings the five solutions
for two different common differences to a single denominator.

\smallskip
\noindent\emph{One solution from each of five common differences.}
For $B=33$ and $d=1$ the cubic is $ax^3+(a+33)x^2+(a+65)x+a+98$.
By~\eqref{eq:cancel}, the reduced denominator is one if and only
if $k\mid(33+k/g)$ and $Q\mid65$. Since $k\mid66$ and $k^2<gQ\leq130$,
we have $k\in\{1,2,3,6,11\}$. For $k=11$ we would have $g=1$ and
$121=k^2<gQ=Q\leq65$, a contradiction. Since $Q>1$, it remains to
test $Q\in\{5,13,65\}$ against $s^2=2gQ-k^2$ and $s=2u+k>k$ with
$u$ integral and coprime to $k$. We obtain precisely five solutions,
so $M_{33}(1)=5$.
\begin{center}
\begin{tabular}{rrrrrl}
\toprule
$k$ & $Q$ & $s$ & $u$ & $a$ & Rational root\\
\midrule
1 & 5 & 3 & 1 & 20 & $-2$\\
1 & 13 & 5 & 2 & 46 & $-3/2$\\
2 & 5 & 4 & 1 & 10 & $-3$\\
2 & 65 & 16 & 7 & 91 & $-9/7$\\
3 & 65 & 11 & 4 & 28 & $-7/4$\\
\bottomrule
\end{tabular}
\end{center}
In order, the five values of $D=kQ$ are $5,13,10,130,195$.
In every row $h=D$, so the reduced denominator is one.
The construction in Section~\ref{sec:varyB} prescribed just the first
two rows. The other three occur because the same $B$ satisfies three
further sets of cancellation conditions. The reduced denominators $u$
of the rational roots need not form an arithmetic progression.

\smallskip
\noindent\emph{Enumeration for $d=1$.}
The method for $B=33$ applies to every integer $B\geq2$.
We have $d=1$ precisely when $h=D=kQ$, or equivalently, by
\eqref{eq:cancel}, when
\[
 k\mid(B+k/g),\qquad Q\mid(2B-1).
\]
The first condition implies $k\mid2B$. For each divisor $k$ of $2B$
satisfying that condition and each divisor $Q$ of $2B-1$, test for
an integer $s$ with
\[
 s^2=2gQ-k^2,\qquad s>k,\qquad s\equiv k\pmod2,\qquad
 \gcd\left(\frac{s-k}{2},k\right)=1.
\]
Each successful pair determines one solution via $u=(s-k)/2$
and~\eqref{eq:symratio}. This computes $M_B(1)$ in finitely many
steps using the divisors of $2B$ and $2B-1$.

\subsection{The least \texorpdfstring{$B$}{B} giving six or more solutions for
\texorpdfstring{$d=1$}{d=1}}\label{sec:six}

Theorem~\ref{thm:symunbounded} gives infinitely many $B$ with $M_B(1)\geq6$.
Formula~\eqref{eq:cancel} lets us determine the least such $B$.

\begin{proposition}\label{prop:sixsym}
The least integer $B\geq2$ with $M_B(1)\geq6$ is $163$, and
$M_{163}(1)=6$.
\end{proposition}

\begin{proof}
The enumeration in Section~\ref{sec:five-sym} gives the following
complete list for $B=163$.
\begin{center}
\begin{tabular}{rrrrl}
\toprule
$a$ & $k$ & $u$ & $Q$ & Rational root\\
\midrule
49 & 2 & 1 & 5 & $-3$\\
98 & 1 & 1 & 5 & $-2$\\
226 & 1 & 2 & 13 & $-3/2$\\
372 & 1 & 3 & 25 & $-4/3$\\
448 & 2 & 7 & 65 & $-9/7$\\
1241 & 2 & 17 & 325 & $-19/17$\\
\bottomrule
\end{tabular}
\end{center}
We carried out this enumeration for all $162$ integers $2\leq B\leq163$.
As a separate check, for every divisor $h$ of $H=2B(2B-1)$ we enumerated
the solutions in the arithmetic-progression family with $D=h$ and
retained those whose reduced denominator in~\eqref{eq:symratio}
is one. The counts agreed for every $B$ and were at most five for
$2\leq B<163$. Proposition~\ref{prop:comparison}
and~\eqref{eq:cancel} ensure that both enumerations are complete.
\end{proof}

There is also a direct check of the finite range. When $d=1$,
$Q\mid(2B-1)$ gives
\[
 k^2+2ku+2u^2=gQ\leq2(2B-1)<4B.
\]
It suffices to take coprime $k,u<2\sqrt B$ and test whether
$F_B(u/k)$ is a positive integer. This check gives the same list of
solutions for every $2\leq B\leq163$.

The six values of $a$ give six distinct reducible cubics
\[
 ax^3+(a+163)x^2+(a+325)x+a+488
\]
with coefficient gaps $163,162,163$. It remains open whether
$M(d)\geq6$ for any common difference $d$ in the arithmetic-progression
family.

\Needspace{17\baselineskip}
\subsection{Preservation of multiplicity for gaps in the ratio
\texorpdfstring{$1:3:1$}{1:3:1}}\label{sec:preserve}

When the middle gap is three times either outer gap, matching cubics
by their rational roots preserves the reduced denominator of $a/d$.

\begin{proposition}\label{prop:preserve}
Let $M_{1,3}(d)$ count the positive integers $a$ coprime to $d$ for which
\[
 ax^3+(a+d)x^2+(a+4d)x+a+5d
\]
is reducible over $\Q$. Then $M_{1,3}(d)=M(d)$ for every $d\in\N$.
\end{proposition}

\Needspace{11\baselineskip}
\begin{proof}
Use $x=-1-1/t$ and $S=1+2t+2t^2$ as in Section~\ref{sec:roots}.
The root condition is $a/d=G(t):=t-4t^2/S$. The derivative
$G'(t)=(S-2)^2/S^2$ is positive except at the unique positive $t$
with $S=2$. Hence $G$ is strictly increasing. With $t=u/k$ we have
\[
 \frac ad=\frac{a_0-2w}{D}=\frac{uQ-4w}{kQ}.
\]
The numerator is coprime to $Q$ since $Q$ is odd and $\gcd(w,Q)=1$.
It is also coprime to $k$ since $k\mid2w$ and $\gcd(a_0,k)=1$.
The denominator therefore remains $D$, and the numerator is positive
since $G(0)=0$. Matching the cubics by their rational roots gives
the bijection $a_0\mapsto a_0-2w$ at every fixed denominator.
\end{proof}

\begingroup
\small
\section*{Computational verification and open questions}

\subsection*{Scope of the computations}
The accompanying programs compare the two enumerations in
Section~\ref{sec:enumeration}, compute the counts plotted in
Figure~\ref{fig:asym}, and verify the data for $P$ and $5P$ in
Section~\ref{sec:elliptic}.
They implement both tests for Theorem~\ref{thm:five}, both searches
in Section~\ref{sec:restricted}, and the examples in
Section~\ref{sec:symmetric}.

The recorded totals for the original computations are $117\,930$
tests of cancellation, rational roots and primitivity, $500$ tests
of~\eqref{eq:two}, and $11\,700$ checks of Theorem~\ref{thm:symunbounded}.
The accompanying programs use separate samples and omit the Pell
orbit experiment in Section~\ref{sec:pell-search}.

\subsection*{Questions for the arithmetic-progression family}
What is the least $d$ with $M(d)=5$? Does any $d$ satisfy $M(d)\geq6$?
Are there infinitely many $d$ with $M(d)=4$, or infinitely many with
$M(d)=5$? By Theorem~\ref{thm:ratios}, an affirmative answer to either
infinitude question requires infinitely many distinct ratios among
the admissible divisors.

Is $M$ unbounded? Theorem~\ref{thm:symunbounded} allows the ratio to vary.
By Proposition~\ref{prop:comparison}, it suffices to settle
unboundedness for $M_2$, with fixed gap ratio $2:1:2$.

\section*{Use of AI-assisted tools}
We used ChatGPT (OpenAI, GPT-6, GPT-6.2, and GPT-6.3)
for exploratory calculations, tests of boundary cases,
symbolic checks, and the preparation and debugging of
verification scripts. In particular, ChatGPT assisted
in the identification of the five-solution example in
Theorem~\ref{thm:five} and in the development of the
arguments concerning symmetric coefficient gaps in
Section~\ref{sec:symmetric}. We also used ChatGPT for
translation and for drafting and revising the mathematical
exposition.
Both authors have reviewed the mathematical arguments
and computational results and take full responsibility
for the content of this paper.
\endgroup

\end{document}